\documentclass[journal]{IEEEtran}

\usepackage{amsmath,amssymb,amsthm}
\usepackage{graphicx}
\usepackage{cite}
\usepackage{url}
\usepackage{booktabs}
\usepackage{algorithm}
\usepackage{algpseudocode}

\graphicspath{{figures/}}

\newtheorem{theorem}{Theorem}
\newtheorem{lemma}{Lemma}

\newcommand{\bh}{\boldsymbol{h}}
\newcommand{\bm}{\boldsymbol{m}}
\newcommand{\bw}{\boldsymbol{w}}
\newcommand{\bx}{\boldsymbol{x}}
\newcommand{\by}{\boldsymbol{y}}
\newcommand{\ba}{\boldsymbol{a}}
\newcommand{\bb}{\boldsymbol{b}}
\newcommand{\bu}{\boldsymbol{u}}
\newcommand{\bv}{\boldsymbol{v}}
\newcommand{\bp}{\boldsymbol{p}}
\newcommand{\bq}{\boldsymbol{q}}
\newcommand{\be}{\boldsymbol{e}}
\newcommand{\br}{\boldsymbol{r}}
\newcommand{\bd}{\boldsymbol{d}}
\newcommand{\bg}{\boldsymbol{g}}
\newcommand{\bn}{\boldsymbol{n}}
\newcommand{\bB}{\boldsymbol{B}}
\newcommand{\bC}{\boldsymbol{C}}
\newcommand{\bE}{\boldsymbol{E}}
\newcommand{\bG}{\boldsymbol{G}}
\newcommand{\bI}{\boldsymbol{I}}
\newcommand{\bP}{\boldsymbol{P}}
\newcommand{\bQ}{\boldsymbol{Q}}
\newcommand{\bS}{\boldsymbol{S}}
\newcommand{\bU}{\boldsymbol{U}}
\newcommand{\bW}{\boldsymbol{W}}
\newcommand{\bX}{\boldsymbol{X}}
\newcommand{\bY}{\boldsymbol{Y}}
\newcommand{\bPi}{\boldsymbol{\Pi}}
\newcommand{\bzero}{\boldsymbol{0}}
\newcommand{\hh}{\hat{\boldsymbol{h}}}
\newcommand{\hm}{\hat{\boldsymbol{m}}}
\newcommand{\bfeta}{\boldsymbol{\eta}}
\newcommand{\A}{\mathcal{A}}
\newcommand{\Hs}{\mathcal{H}}
\newcommand{\F}{\mathbb{F}}
\newcommand{\C}{\mathbb{C}}
\newcommand{\R}{\mathbb{R}}
\newcommand{\E}{\mathbb{E}}
\newcommand{\Pro}{\mathbb{P}}
\newcommand{\norm}[1]{\|#1\|}
\newcommand{\ip}[2]{\langle #1,#2\rangle}
\newcommand{\re}{\operatorname{Re}}
\newcommand{\tr}{\operatorname{tr}}
\newcommand{\diag}{\operatorname{diag}}
\newcommand{\mumax}{\mu_{\max}}

\begin{document}

\title{Blind Deconvolution via Invex Optimization}

\author{Samuel~Pinilla,~\IEEEmembership{Member,~IEEE}, Karen~Egiazarian,~\IEEEmembership{Fellow Member,~IEEE}
\thanks{S. Pinilla is with Diamond Light Source, Harwell Science Campus, Chilton-Didcot
OX11 0DE, U.K. (e-mail: spinilla@ieee.org). K.~Egiazarian is with the Zaven \& Sonia Akian College of Science \& Engineering, American University of Armenia, Yerevan, Armenia, and with the Computing Sciences Unit, Tampere University, Tampere, Finland.}}

\markboth{IEEE Transactions on Signal Processing}
{Pinilla: Blind Deconvolution via Invex Optimization}

\maketitle

\begin{abstract}
Blind deconvolution recovers two unknown signals from their convolution. When the signals lie in known subspaces of dimensions $K$ and $N$, convex methods lift the problem to $K\times N$ matrices, whereas methods that work directly on the signals are non-convex, and most of their guarantees concern the iterates of one algorithm. This paper shows that the problem can be posed, without lifting, as the minimization of an \emph{invex} function, one whose stationary points are all global minimizers. One signal is eliminated by least squares, and the other is restricted to a convex set of fixed radius around an anchor computed from the data, with a bound on its flatness in frequency. For a random Gaussian subspace and a number of samples proportional to $K+N$, up to a logarithm and coherence factors, we prove that the objective is invex on this set and that the true pair is its only stationary point, up to the unavoidable scaling. The result is stable: for white noise of level $\sigma$, small compared with the signal, every stationary point has with high probability an error of the order of $\sigma\sqrt{K+N}$, the best possible order for any estimator. For exact data, the proof also yields a projected gradient method that converges linearly from every point of the set. Experiments confirm the theory and show recovery from fewer samples than nuclear norm minimization, at a rate similar to that of regularized gradient descent. In channel estimation, the error is close to that with known symbols.
\end{abstract}

\begin{IEEEkeywords}
Bilinear inverse problems, blind deconvolution, channel estimation, global optimality, invexity, non-convex optimization.
\end{IEEEkeywords}

\section{Introduction}

\IEEEPARstart{B}{lind} deconvolution separates two signals $\bw$ and $\bx$ given only their convolution. It arises in image deblurring~\cite{kundur1996,levin2011}, channel estimation~\cite{ahmed2014}, self-calibration~\cite{ling2015selfcal} and phaseless imaging~\cite{pinilla2021asilomar}. The problem is ill-posed unless the signals are structured, and a common model places them in known subspaces, $\bw=\bB\bh$ and $\bx=\bC\bm$ with $\bh$ and $\bm$ of dimensions $K$ and $N$~\cite{ahmed2014,li2016identifiability}. The $L$ samples of the convolution are then bilinear in $(\bh,\bm)$, and the pair can be determined only up to a scaling $(\alpha\bh,\alpha^{-1}\bm)$.

This structure is natural in applications. In communications, $\bw$ is a channel with a few taps and $\bx$ a message spread by a known code, so $\bB$ consists of columns of the identity and $\bC$ is the code~\cite{ahmed2014}. In imaging, $\bw$ is a blur kernel of small support. In array calibration, $\bw$ contains the unknown gains of the sensors, which are often smooth and described by a few parameters~\cite{ling2015selfcal}. In all these cases the unknowns are few, but the model multiplies them with each other, so the natural least-squares misfit is a non-convex function of the pair.

Two routes are available. The first makes the problem convex by lifting it to a space of matrices, at the price of many more unknowns. The second keeps the original unknowns and controls the path of an algorithm from a good initial point. This paper takes a third route: it keeps the original unknowns and changes the \emph{problem}, so that it has no stationary points other than the solution. The guarantee then belongs to the objective and its feasible set, and not to an algorithm, its initial point or its step sizes. It also says something about the output of a computation: a point that is stationary on the set is the solution, however it was found.

\subsection{Related Work}

\emph{Convex and iterative methods.} Ahmed, Recht and Romberg~\cite{ahmed2014} observed that the samples are linear in the matrix $\bh\bm^T$ and recovered it by nuclear norm minimization. The program is convex and has a recovery guarantee, but its unknown has $KN$ entries instead of $K+N$. This motivated methods that act directly on the two signals. Li \emph{et al.}~\cite{li2019rapid} start a regularized gradient descent from a spectral estimate and prove geometric convergence within a relative error of $1/15$ from the solution. Ma \emph{et al.}~\cite{ma2020implicit} show that the regularization is not needed, Huang and Hand~\cite{huang2018} remove the scaling with a quotient manifold, and Dong and Shi~\cite{dong2019} prove convergence of gradient descent from a random start. Similar methods, with a smoothed misfit, recover signals from intensities~\cite{pinilla2018smoothing} and laser pulses from the spectral magnitudes of products with their own shifts~\cite{pinilla2019frog}. For noisy data, Chen \emph{et al.}~\cite{chen2023noisy} show that a convex and a non-convex method reach the minimax rate up to logarithms. These results describe one algorithm or one estimator (Table~\ref{tab:cmp}). The analysis in~\cite{li2019rapid} also implies that, for exact data, the regularized objective has no spurious stationary point near the solution, on a set defined by the unknown solution itself. Here the set is built around an anchor computed from the data, and it is not a small neighborhood of the solution.

\emph{Landscape results.} For other low-rank problems, the shape of the objective is well understood~\cite{chi2019}. A non-convex misfit for phase retrieval has no spurious local minimizers when the measurements are Gaussian and sufficiently many~\cite{sun2018}, and neither has a common objective for the completion of positive semidefinite matrices~\cite{ge2016}. Such results allow saddle points, so an algorithm must be able to leave them, whereas here the feasible set contains no stationary point other than the solution. Zhang \emph{et al.}~\cite{zhang2021sparse} study the landscape of blind deconvolution when one signal is short and the other sparse, a different model from the one considered here. Under the subspace model, results on the objective exist when both subspaces are random, for an $\ell_1$ misfit~\cite{diaz2019} and for regularized least squares~\cite{mcrae2026}. When one is deterministic, Cambareri and Jacques~\cite{cambareri2019} obtain one for sensor calibration, with gains known in advance to be within $1/31$ of a constant, and Charisopoulos \emph{et al.}~\cite{charisopoulos2021} near the solution. The latter rests on a near-isometry over all matrices of rank two, whose analysis asks, for filters with short support, for $L$ of the order of $K(K+N)$, up to logarithms (Appendix~\ref{app:rank2}), instead of $K+N$.

\emph{Invexity.} Functions whose stationary points are all global minimizers are called \emph{invex}~\cite{hanson1981,benisrael1986}. They include the convex functions and keep the property that makes these useful: a method that finds a stationary point solves the problem. Invexity has led to global guarantees for non-convex regularizers~\cite{pinilla2022improved}, for signal restoration~\cite{pinilla2024invex} and for the alternating direction method of multipliers with invex losses~\cite{pinilla2024admm}, where the unknown is observed through a linear map. In blind deconvolution the map is bilinear, and the invexity of a loss does not carry over to the composition: the origin is always a spurious stationary point. An invex formulation must therefore be built from the structure of the problem.

\begin{table}[t]
\centering
\caption{Guarantees for exact data with deterministic $\bB$ and Gaussian $\bC$ (constants omitted; coherences defined in Section~\ref{sec:form}; $\mu\ge\mu_0$ is a chosen bound)}
\label{tab:cmp}
\setlength{\tabcolsep}{3pt}
\begin{tabular}{@{}lccc@{}}
\toprule
 & Unknowns & Guarantee on & Samples $L$ \\
\midrule
\cite{ahmed2014} & $KN$ & convex program & $(\mumax^2K+\mu_0^2N)\log^3L$ \\
\cite{li2019rapid} & $K+N$ & iterates, spectral start & $\mu^2\max(K,N)\log^2L$ \\
\cite{ma2020implicit} & $K+N$ & iterates, spectral start & $\mu_0^2K\log^9L$ ($K=N$) \\
\cite{dong2019} & $K+N$ & iterates, random start & $\mu_0^2\max(K,N)\log^{12}L$ \\
Ours & $K$ & objective on the set $\Hs$ & $\mu^2(K\log K+N)$ \\
 & & and iterates in $\Hs$ & $\ {}+\mumax^2K\log K$ \\
\bottomrule
\end{tabular}
\end{table}

\subsection{Contributions}

\begin{enumerate}
\item \emph{An invex formulation.} We pose a problem in $\bh$ alone over a convex set, with $\bm$ eliminated by least squares. The set is given by an anchor computed from the data, a fixed radius and a bound $\mu$ on the flatness of the filter in frequency, which the user chooses. If the set contains the solution, and under a near-isometry in which only one factor per term is free, the objective is invex on this set, with an explicit kernel, and the solution is its only stationary point (Theorem~\ref{thm:inv}).
\item \emph{Stability.} Under the same near-isometry, and for errors in the data of any kind, random or adversarial, we bound the distance from \emph{every} stationary point to the solution, as long as the set still contains the solution (Theorem~\ref{thm:noise}). With the anchor computed from the data, this holds for errors that are small compared with the signal (Theorem~\ref{thm:main}).
\item \emph{Recovery from the data.} For Gaussian $\bC$ and deterministic $\bB$, all assumptions hold with high probability once $\mu$ exceeds the flatness of the true filter by a factor $\sqrt5/2$ and $L$ is of the order of $K+N$, up to a logarithm and coherence factors. White noise of level $\sigma$, below a fixed fraction of the signal, then causes an error of the order of $\sigma\sqrt{K+N}$ at every stationary point, up to a term that depends only on the probability of failure (Theorem~\ref{thm:main}). We also show that no estimator can improve the order $\sigma\sqrt{K+N}$ over the signals covered by the theorem.
\item \emph{A convergent algorithm.} For exact data, and under the assumptions of the first item, a projected gradient method converges linearly to the solution from every point of the set (Theorem~\ref{thm:rate}).
\end{enumerate}
The proofs rest on three observations. First, eliminating $\bm$ makes the residual orthogonal to all signals $\A(\bh,\cdot)$, which removes most terms from the derivative of the objective in the direction of the solution. Second, the remaining term that is hard to control can be rewritten so that only the true filter appears in it, and not its component orthogonal to $\bh$, for which no near-isometry is available with this number of samples. Third, the linear normalization turns the unavoidable scaling into a bound on angles: no point of the set is orthogonal to the solution. The derivative in the direction of the solution is then negative, and proportional to the objective itself, on the whole set. This inequality gives invexity, uniqueness and the convergence rate, and its counterpart with noise gives stability.

Variable elimination~\cite{golub1973}, the spectral estimate~\cite{li2019rapid} and linear normalizations~\cite{ling2018selfcal,cambareri2019} are known tools. New here are their combination into one problem without spurious stationary points, and its analysis on a set of fixed radius for filters that need not be close to a known one.

Section~\ref{sec:form} presents the formulation, Section~\ref{sec:theory} the theory, Section~\ref{sec:alg} the algorithm and Section~\ref{sec:exp} the experiments. The probabilistic part of the proofs is in Appendix~\ref{app:iso}.

\emph{Notation:} $\F$ is $\R$ or $\C$, $\ip\bu\bv=\bu^H\bv$, $\norm\cdot$ is the Euclidean or spectral norm, $\norm\cdot_F$ the Frobenius norm, $\odot$ the entrywise product, and $D\varphi(\bh)[\bd]$ the derivative of $\varphi$ at $\bh$ in the direction $\bd$.

\section{Invex Formulation}\label{sec:form}

In the Fourier domain the convolution is an entrywise product, and the data are
\begin{equation}
\begin{gathered}
  \by=\by_0+\bn,\quad \by_0=\A(\bh_0,\bm_0),\\ \A(\bh,\bm)=(\bB\bh)\odot(\bC\bm)\in\C^L ,
\end{gathered}
  \label{eq:model}
\end{equation}
where $\bB\in\C^{L\times K}$ and $\bC\in\C^{L\times N}$ now denote the subspace bases after the discrete Fourier transform (DFT), $\bh_0\in\F^K$, $\bm_0\in\F^N$ are non-zero, and $\bn$ is an error; constant factors of the DFT are absorbed in $\bC$. As in~\cite{ahmed2014}, $\bB$ is deterministic with $\bB^H\bB=\bI$ and rows $\bb_\ell^H$, and $\bC=\bU\bG$ with $\bU$ unitary and $\bG\in\F^{L\times N}$ with independent standard Gaussian entries. For $\F=\R$, $\bU$ is the DFT, $\bB$ is the DFT of a real matrix and $\bn$ is the DFT of a real vector. Two coherences enter: $\mumax^2=\frac LK\max_\ell\norm{\bb_\ell}^2\ge1$, which equals $1$ for filters of length $K$, and the flatness of the true filter in frequency, $\mu_0=\sqrt L\,\norm{\bB\bh_0}_\infty/\norm{\bh_0}\ge1$.

The least-squares misfit $\frac12\norm{\A(\bh,\bm)-\by}^2$ is not invex in $(\bh,\bm)$, because the origin is a stationary point and not a minimizer. We remove this point, and the scaling, by a linear normalization of $\bh$, and eliminate $\bm$. Given an \emph{anchor} $\ba\in\F^K$ with $\norm\ba=1$, a radius $\rho$ and a flatness bound $\mu$, we solve
\begin{equation}
  \underset{\bh\in\Hs}{\text{minimize}}\ \varphi(\bh),\qquad \varphi(\bh)=\min_{\bm\in\F^N}\tfrac12\norm{\A(\bh,\bm)-\by}^2 ,
  \tag{P}\label{eq:P}
\end{equation}
\begin{equation}
  \Hs=\big\{\bh:\ip\ba\bh=1,\ \norm{\bh-\ba}\le\rho,\ \sqrt L\,\norm{\bB\bh}_\infty\le\mu\big\}.
  \label{eq:H}
\end{equation}
The set $\Hs$ is convex and compact. The anchor is the leading left singular vector of
\begin{equation}
  \A^*(\by)=\bB^H\diag(\by)\,\overline{\bC} ,
  \label{eq:anchor}
\end{equation}
which power iterations compute with products by $\bB$, $\bC$ and their adjoints only, so no $K\times N$ matrix is stored.

If $\ip\ba{\bh_0}\ne0$, the member of the solution orbit that satisfies the normalization is $\hh=\bh_0/\ip\ba{\bh_0}$, with $\hm=\ip\ba{\bh_0}\bm_0$ and $\A(\hh,\hm)=\by_0$. We call $\hh$ the \emph{target} and let $\tau=\norm{\hh-\ba}$, the tangent of the angle between $\ba$ and $\bh_0$; thus $\tau$ measures the quality of the anchor.

The restriction to $\Hs$ is needed. Since $\varphi(\alpha\bh)=\varphi(\bh)$ for $\alpha\neq0$, $\varphi$ is a function of the direction of $\bh$, and for $\bn=\bzero$, if $\A$ were an exact isometry on matrices $\bh\bm^T$ it would equal $\frac12\norm{\bh_0}^2\norm{\bm_0}^2(1-\cos^2\angle(\bh,\bh_0))$, which is also stationary at every $\bh\perp\bh_0$. The condition $\rho\tau<1$ used below excludes these points from the ball.

\section{Global Optimality and Recovery}\label{sec:theory}

A differentiable $\varphi$ is invex on $\Hs$ if there is a kernel $\bfeta$ with $\varphi(\bh')-\varphi(\bh)\ge D\varphi(\bh)[\bfeta(\bh',\bh)]$ for all $\bh,\bh'\in\Hs$~\cite{hanson1981}. A point $\bh\in\Hs$ is stationary for~\eqref{eq:P} if $D\varphi(\bh)[\bh'-\bh]\ge0$ for all $\bh'\in\Hs$.

\subsection{What Is Needed From the Measurements}

Let $S_\mu=\{\bh:\norm\bh=1,\sqrt L\norm{\bB\bh}_\infty\le\mu\}$. Every $\bh\in\Hs$ has $\norm\bh\ge1$, so $\bh/\norm\bh\in S_\mu$. With $\norm{\bh_0}=\norm{\bm_0}=1$ and $\delta\in(0,\frac12)$, consider
\begin{align}
  \big|\norm{\A(\bh,\bu)}^2-\norm\bu^2\big|&\le\delta\norm\bu^2, \tag{I1}\label{I1}\\
  |\ip{\A(\bh,\bu)}{\A(\bp,\bm_0)}|&\le\delta\norm\bu\norm\bp\quad\text{if }\bp\perp\bh, \tag{I2}\label{I2}\\
  \big|\norm{\A(\bp,\bm_0)}^2-\norm\bp^2\big|&\le\delta\norm\bp^2, \tag{I3}\label{I3}\\
  \norm{\A^*(\by_0)-\bh_0\bm_0^T}&\le\delta/\sqrt2 , \tag{I4}\label{I4}
\end{align}
for all $\bh\in S_\mu$, $\bu\in\F^N$ and $\bp\in\F^K$. Together, (I1)--(I3) say that $\A$ nearly preserves the norm of matrices $\bh\bu^T+\bp\bm_0^T$ in which only $\bu$ and $\bp$ are free. Condition (I4) concerns the anchor.

\begin{lemma}[Near-isometry]\label{lem:iso}
Let $\mu\ge\mu_0$, $\delta\in(0,\frac12)$ and $\epsilon\in(0,1)$. If
\begin{align}
  L&\ge\frac{200\mu^2}{\delta^2}\Big[2K\log\frac{360\mumax\sqrt K}\delta+5N+\log\frac{12}\epsilon\Big],\label{eq:L1}\\
  L&\ge\frac{96\mumax^2}{\delta^2}K\log\frac{4K}\epsilon ,\label{eq:L2}
\end{align}
then \eqref{I1}--\eqref{I4} hold together with probability at least $1-\epsilon$.
\end{lemma}

The proof (Appendix~\ref{app:iso}) combines concentration of Gaussian quadratic forms~\cite{laurent2000}, a net over $S_\mu$ and a matrix Bernstein inequality~\cite{tropp2012}. For a fixed flat $\bh$ and a fixed $\bu$, $\norm{\A(\bh,\bu)}^2$ is a quadratic form in a Gaussian vector with trace $1$ and spectral norm at most $\mu^2/L$, so it concentrates at a rate set by $L/\mu^2$; this is where flatness enters. The terms with $\bm_0$ are controlled by a $K\times K$ random matrix that does not depend on the free factor $\bu$, plus a part that is linear in a Gaussian matrix independent of $\bC\bm_0$. The order of $L$ is far below $KN$, which a near-isometry on all matrices would require. The restriction to one free factor per term is essential: with a flat $\bh$ and $\hh$, the part of $\hh$ orthogonal to $\bh$ need not be flat, and $\A$ is not a near-isometry on its products with all $\bv\in\F^N$ when $L$ is small compared with $KN$; a related obstruction for the lifted program is in~\cite{krahmer2021}. The next proof is built to avoid this case.

\subsection{Invexity and Uniqueness}

\begin{theorem}[Invexity]\label{thm:inv}
Let $\bn=\bzero$. Let \eqref{I1}--\eqref{I3} hold with $\delta<\frac12$, let $\hh\in\Hs$ and $\rho\tau<1$. Assume
\begin{equation}
  \theta=\frac{\delta\sqrt{1+\delta}}{\sqrt{(1-\delta)(1-2\delta)}}\cdot\frac{\sqrt{(1+\rho^2)(1+\tau^2)}}{1-\rho\tau}<1
  \label{eq:theta}
\end{equation}
and let $\kappa=(1-\theta)\frac{1-\rho\tau}{1+\rho^2}>0$. Then, for all $\bh,\bh'\in\Hs$,
\begin{equation}
  \varphi(\bh')-\varphi(\bh)\ge D\varphi(\bh)[\bfeta(\bh)],\quad \bfeta(\bh)=\tfrac1{2\kappa}(\hh-\bh),
  \label{eq:kernel}
\end{equation}
so $\varphi$ is invex on $\Hs$. The only stationary point of~\eqref{eq:P} is $\hh$, and its inner minimizer is $\hm$.
\end{theorem}

\begin{IEEEproof}
Fix $\bh\in\Hs$. By \eqref{I1} the inner minimizer $\bm$ is unique and smooth in $\bh$. With $\br=\A(\bh,\bm)-\by$, optimality gives
\begin{equation}
  \ip\br{\A(\bh,\bu)}=0\ \ \forall\bu,\qquad D\varphi(\bh)[\bd]=\re\ip\br{\A(\bd,\bm)} .
  \label{eq:opt}
\end{equation}
Write $\hh=c\,\bh+\bp$ with $\bp\perp\bh$, $c=\ip\bh\hh/\norm\bh^2$, and $\bm=c\,\hm+\be$. By bilinearity $\br=\A(\bh,\be)-\A(\bp,\hm)$, so \eqref{eq:opt} yields $\norm\br^2=-\ip\br{\A(\bp,\hm)}$.

\emph{Size of $\be$ and $\br$.} $\A(\bh,\be)$ is the projection of $\A(\bp,\hm)$ on the range of $\A(\bh,\cdot)$. By \eqref{I1} and \eqref{I2}, $\norm{\A(\bh,\be)}\le\frac{\delta\norm\bp\norm\hm}{\sqrt{1-\delta}}$ and $\norm\be\le\frac{\delta\norm\bp\norm\hm}{(1-\delta)\norm\bh}$, and with \eqref{I3}
\begin{equation}
  \norm\br^2=\norm{\A(\bp,\hm)}^2-\norm{\A(\bh,\be)}^2\ge\tfrac{1-2\delta}{1-\delta}\norm\bp^2\norm\hm^2 .
  \label{eq:rlow}
\end{equation}

\emph{Derivative toward $\hh$.} Terms $\A(\bh,\cdot)$ do not contribute, by \eqref{eq:opt}, so
\begin{align*}
  D\varphi(\bh)[\hh-\bh]&=\re\ip\br{\A(\bp,c\,\hm+\be)}\\
  &=-\re(c)\norm\br^2+\re\ip\br{\A(\hh,\be)} ,
\end{align*}
where $\bp$ was replaced by $\hh=c\bh+\bp$ in the last term. This is the key step, since \eqref{I1} applies to $\hh$, which is flat, but not to $\bp$. Then $\norm{\A(\hh,\be)}\le\sqrt{1+\delta}\,\norm\hh\norm\be$, the bound on $\norm\be$ and \eqref{eq:rlow} give
\[
  |\ip\br{\A(\hh,\be)}|\le\frac{\delta\sqrt{1+\delta}}{\sqrt{(1-\delta)(1-2\delta)}}\,\frac{\norm\hh}{\norm\bh}\,\norm\br^2 .
\]

\emph{Angles.} Let $\beta$ be the angle between $\bh$ and $\hh$ for the inner product $\re\ip\cdot\cdot$, so $\re(c)=\frac{\norm\hh}{\norm\bh}\cos\beta$. Both $\bh-\ba$ and $\hh-\ba$ are orthogonal to $\ba$, hence $\beta\le\arctan\rho+\arctan\tau$ and
\begin{equation}
  \cos\beta\ge\chi:=\frac{1-\rho\tau}{\sqrt{(1+\rho^2)(1+\tau^2)}} .
  \label{eq:chi}
\end{equation}
Also $\re\ip\bh\hh\ge1-\rho\tau$ and $\norm\bh^2\le1+\rho^2$, so $\re(c)\ge\frac{1-\rho\tau}{1+\rho^2}$. Altogether,
\begin{equation}
  D\varphi(\bh)[\hh-\bh]\le-(1-\theta)\re(c)\norm\br^2\le-2\kappa\,\varphi(\bh) .
  \label{eq:key}
\end{equation}
Since $\varphi(\bh')\ge0$, this is \eqref{eq:kernel}. If $\bh$ is stationary, then $\bh'=\hh$ in the definition and \eqref{eq:key} give $\br=\bzero$, so $\bp=\bzero$ by \eqref{eq:rlow}, and $\ip\ba\bh=\ip\ba\hh=1$ forces $c=1$. Thus $\bh=\hh$ and $\bm=\hm$.
\end{IEEEproof}

The theorem is a statement on the objective and holds for any method that finds a stationary point. The kernel $\bfeta$ is explicit: up to a factor, it is the direction to the solution. The factor $\kappa$ measures how much of the objective is seen by the derivative. For $\delta\to0$ it tends to $(1-\rho\tau)/(1+\rho^2)$, which depends only on the size of the set and the quality of the anchor. A larger set admits poorer anchors but has a smaller $\kappa$. For a convex function with minimum value zero at $\hh$, \eqref{eq:key} holds with $2\kappa=1$; here $\varphi$ need not be convex, and $\kappa$ is positive because of the bound on the angle between $\bh$ and $\hh$.

\subsection{Stability}

The same argument controls the stationary points for noisy data. The size of the error is measured by
\begin{equation}
  \nu=\min\big\{\norm{\A^*(\bn)},\ \sqrt{1+\delta}\,\norm\bn\big\} .
  \label{eq:nu}
\end{equation}
The second value is of use for adversarial errors. The first is much smaller for random ones, as Theorem~\ref{thm:main} shows. Let $\omega=\sqrt{\frac{1-2\delta}{1-\delta}}$ and $\varrho=\sqrt{\frac{1+\delta}{1-\delta}}$.

\begin{theorem}[Stability]\label{thm:noise}
Let \eqref{I1}--\eqref{I3} hold, and let $\delta$, $\hh$, $\rho$, $\tau$ and $\theta$ satisfy the assumptions of Theorem~\ref{thm:inv}. For an arbitrary error $\bn$, every stationary point $\bh$ of~\eqref{eq:P}, with inner minimizer $\bm$, satisfies
\begin{gather}
  \norm{\bh\bm^T-\bh_0\bm_0^T}_F\le\sqrt{\kappa_1^2+\kappa_2^2}\ \nu ,\label{eq:noise}\\
  \kappa_1=\frac1\omega\Big(\frac{b_1}{a_1}+\sqrt{\frac{b_2}{a_1}}\Big),\qquad \kappa_2=\frac{1+\delta\kappa_1}{1-\delta},\nonumber
\end{gather}
where $a_1=(1-\theta)\chi$, $b_1=\frac{1+\delta(1+\varrho)}{(1-\delta)\,\omega}+\frac{\sqrt{1+\delta}}{1-\delta}$ and $b_2=\frac{1+\varrho}{1-\delta}$.
\end{theorem}

\begin{IEEEproof}
We first show that
\begin{equation}
  |\ip{\A(\bq,\bu)}\bn|\le\nu\norm\bq\norm\bu
  \label{eq:nuprop}
\end{equation}
if $\bq$ is a multiple of an element of $S_\mu$ or $\bu$ is a multiple of $\bm_0$. Indeed $\ip{\A(\bq,\bu)}\bn=\bq^H\A^*(\bn)\bar\bu$ gives the first value in~\eqref{eq:nu}, and \eqref{I1} or \eqref{I3} with the Cauchy--Schwarz inequality gives the second. These are the only products with $\bn$ that we need.

Keep the notation $\hh=c\,\bh+\bp$, $\bm=c\,\hm+\be$ and $\br=\A(\bh,\bm)-\by$ of the previous proof. Now $\br=\A(\bh,\be)-\A(\bp,\hm)-\bn$, and~\eqref{eq:opt} still holds. Let $\bPi$ be the orthogonal projector on the range of $\A(\bh,\cdot)$, $\bPi^\perp=\bI-\bPi$, and
\[
  x=\norm\bp\norm\hm,\quad y=\norm\bh\norm\be,\quad w=\norm{\bPi^\perp\A(\bp,\hm)} .
\]
Then $\A(\bh,\be)=\bPi(\A(\bp,\hm)+\bn)$ and $\br=-\bPi^\perp(\A(\bp,\hm)+\bn)$.

\emph{Projections.} By \eqref{I1}, a unit vector in the range of $\A(\bh,\cdot)$ is $\A(\bh/\norm\bh,\bu)$ with $\norm\bu\le(1-\delta)^{-1/2}$. So \eqref{I2} and \eqref{eq:nuprop} give
\[
\begin{gathered}
  \norm{\bPi\A(\bp,\hm)}\le\frac{\delta x}{\sqrt{1-\delta}},\qquad\norm{\bPi\bn}\le\frac\nu{\sqrt{1-\delta}},\\
  y\le\frac{\norm{\A(\bh,\be)}}{\sqrt{1-\delta}}\le\frac{\delta x+\nu}{1-\delta},
\end{gathered}
\]
and, as in \eqref{eq:rlow}, $w\ge\omega x$. As $\ip{\bPi^\perp\bv}\bn=\ip\bv\bn-\ip{\bPi\bv}{\bPi\bn}$,
\begin{align}
  |\ip{\bPi^\perp\A(\bp,\hm)}\bn|&\le\nu x+\frac{\delta x\,\nu}{1-\delta}=\frac{\nu x}{1-\delta},\label{eq:cross1}\\
  |\ip{\bPi^\perp\A(\hh,\be)}\bn|&\le(1+\varrho)\,\nu\norm\hh\norm\be .\label{eq:cross2}
\end{align}
For~\eqref{eq:cross2} we used that $\hh/\norm\hh\in S_\mu$, so that \eqref{eq:nuprop} and $\norm{\A(\hh,\be)}\le\sqrt{1+\delta}\,\norm\hh\norm\be$ apply.

\emph{Stationarity.} As in the previous proof,
\[
  D\varphi(\bh)[\hh-\bh]=\re\,c\ip\br{\A(\bp,\hm)}+\re\ip\br{\A(\hh,\be)} ,
\]
and at a stationary point this is non-negative. Insert $\br$ and use \eqref{eq:cross1} and \eqref{eq:cross2}:
\[
  \re(c)\,w^2\le\frac{|c|\,\nu x}{1-\delta}+\big[\sqrt{1+\delta}\,w+(1+\varrho)\nu\big]\norm\hh\norm\be .
\]
Let $q=\norm\hh/\norm\bh$, so that $\norm\hh\norm\be=qy$, $|c|\le q$ and $\re(c)\ge\chi q$. Divide by $q$ and insert the bounds on $y$ and $x\le w/\omega$. By the definition of $\theta$, $\sqrt{1+\delta}\,\frac{\delta}{(1-\delta)\omega}=\theta\chi$, so
\[
  (1-\theta)\chi\,w^2\le b_1\nu w+b_2\nu^2 .
\]
Hence $w\le\big(\frac{b_1}{a_1}+\sqrt{b_2/a_1}\big)\nu$, i.e., $x\le\kappa_1\nu$ and $y\le\kappa_2\nu$. Finally $\bh\bm^T-\bh_0\bm_0^T=\bh\bm^T-\hh\hm^T=\bh\be^T-\bp\hm^T$, and the two terms are orthogonal because $\bp\perp\bh$.
\end{IEEEproof}

No assumption is made on $\bn$, which may depend on $\bB$, $\bC$ and the signals, and the bound holds for every stationary point, not only for the global minimizer.

\subsection{Recovery From the Data}

We now combine the results. All quantities in~\eqref{eq:P} are computed from the data, except the flatness bound $\mu$. We call $\bn$ \emph{white Gaussian noise of level $\sigma$} if it is independent of $\bC$ and has independent complex Gaussian entries with $\E|n_\ell|^2=\sigma^2$ (for $\F=\C$), or is the unitary DFT of a real vector with independent $\mathcal N(0,\sigma^2)$ entries (for $\F=\R$).

\begin{theorem}[Recovery]\label{thm:main}
Let $\ba$ be the leading left singular vector of~\eqref{eq:anchor}, $\rho=\frac12$ and $\mu\ge\frac{\sqrt5}2\mu_0$, and let \eqref{eq:L1} and \eqref{eq:L2} hold with $\delta=\frac1{16}$. With probability at least $1-\epsilon$, the following two statements hold.
\begin{enumerate}
\item \emph{Exact data.} If $\bn=\bzero$, $\varphi$ is invex on $\Hs$ with $\kappa\ge\frac12$, and its only stationary point $\hh$ gives $\hh\hm^T=\bh_0\bm_0^T$.
\item \emph{Arbitrary errors.} For all $\bn$ with $\norm{\A^*(\bn)}\le\frac1{120}\norm{\bh_0}\norm{\bm_0}$, every stationary point of~\eqref{eq:P} satisfies
\begin{equation}
  \norm{\bh\bm^T-\bh_0\bm_0^T}_F\le7\min\big\{\norm{\A^*(\bn)},\,1.04\,\norm\bn\big\} .
  \label{eq:seven}
\end{equation}
\end{enumerate}
\begin{enumerate}
\setcounter{enumi}{2}
\item \emph{White noise.} Let $\bn$ be white Gaussian noise of level $\sigma$ and $\sigma_*=\sigma\big(\sqrt K+\sqrt N+\sqrt{2\log(4/\epsilon)}\big)$. If $\sigma_*\le\frac1{180}\norm{\bh_0}\norm{\bm_0}$, then with probability at least $1-2\epsilon$ every stationary point of~\eqref{eq:P} satisfies
\begin{equation}
  \norm{\bh\bm^T-\bh_0\bm_0^T}_F\le11\,\sigma_* .
  \label{eq:white}
\end{equation}
\end{enumerate}
\end{theorem}

\begin{IEEEproof}
Let $\norm{\bh_0}=\norm{\bm_0}=1$ and let \eqref{I1}--\eqref{I4} hold, which has probability at least $1-\epsilon$ by Lemma~\ref{lem:iso}.

\emph{Parts 1 and 2.} Let $\bE=\A^*(\by)-\bh_0\bm_0^T$, so $\norm\bE\le\frac\delta{\sqrt2}+\frac1{120}$ by \eqref{I4}. As $\ba$ is a leading left singular vector, $|\ip\ba{\bh_0}|\ge\norm{\A^*(\by)}-\norm\bE\ge1-2\norm\bE>\frac2{\sqrt5}$. So $\tau<\frac12=\rho$ and $\norm\hh=\sqrt{1+\tau^2}\le\frac{\sqrt5}2$. Hence $\sqrt L\norm{\bB\hh}_\infty\le\frac{\sqrt5}2\mu_0\le\mu$ and $\hh\in\Hs$. In \eqref{eq:theta} the first factor is below $0.0712$ and the second at most $\frac53$, so $\theta<0.119$, $\kappa>\frac12$ and $\chi\ge\frac35$. Theorem~\ref{thm:inv} gives part~1. In Theorem~\ref{thm:noise}, $\kappa_1<6.71$ and $\kappa_2<1.52$, so the constant is below $6.9$, which gives part~2. As \eqref{I1}--\eqref{I3} hold for all of $S_\mu$ at once, the dependence of $\ba$ on $\bC$ and $\bn$ is harmless.

\emph{Part 3.} We bound $\norm{\A^*(\bn)}$. Let $\bQ=\bB^H\diag(\bn)\overline\bU$, so that $\A^*(\bn)=\bQ\,\overline\bG$. For $\F=\R$, $\bQ$ is real, because $\bB$ and $\bn$ are DFTs of a real matrix and a real vector. Moreover $\bQ\bQ^H=\sigma^2\bS'$ with $\bS'=\sum_\ell\sigma^{-2}|n_\ell|^2\bb_\ell\bb_\ell^H$, and $\sigma^{-1}\bn$ has the distribution of $\bC\bm_0$. By Event~2 in Appendix~\ref{app:iso}, $\norm{\bS'}\le1+\frac\delta2$ outside an event of probability $\frac\epsilon2$. By the polar decomposition $\bQ=\sigma\bS'^{1/2}\bW^H$ with a matrix $\bW$ that has orthonormal columns. As $\bn$ and $\bG$ are independent, $\bW^H\overline\bG$ is, given $\bn$, a $K\times N$ standard Gaussian matrix, whose norm is at most $\sqrt2(\sqrt K+\sqrt N+s)$ with probability at least $1-2e^{-s^2/2}$. Take $s=\sqrt{2\log(4/\epsilon)}$. Then
\[
  \norm{\A^*(\bn)}\le\sqrt{2(1+\tfrac1{32})}\;\sigma_*\le\tfrac32\,\sigma_*\le\tfrac1{120} ,
\]
and~\eqref{eq:seven} gives the bound $\frac{21}2\sigma_*$.
\end{IEEEproof}

\emph{Sample size.} Conditions~\eqref{eq:L1} and~\eqref{eq:L2} ask for $L$ of the order of $\mu^2(K\log K+N)+\mumax^2K\log K$, for bounded $\mumax$ and fixed $\epsilon$. This is the number of unknowns up to one logarithm and the coherences, and the radius of $\Hs$ does not shrink with $K$, $N$ or $L$.

\emph{Optimality of the noise level.} White noise has $\norm\bn\approx\sigma\sqrt L$, so~\eqref{eq:white} improves the bound by $\norm\bn$ by a factor of the order of $\sqrt{L/(K+N)}$, and the error does not grow with $L$ at a fixed level per sample. The order cannot be improved on the class of signals that Theorem~\ref{thm:main} covers, i.e., the pairs with $\mu_0\le\frac2{\sqrt5}\mu$ and $\norm{\bh_0}\norm{\bm_0}\ge180\,\sigma_*$. Let $\delta=\frac1{16}$ and $\epsilon\le\frac1{10}$, let some filter have a flatness below $\frac2{\sqrt5}\mu$, and let $\widehat{\bX}$ be any estimator of $\bh_0\bm_0^T$ from $\by$ and $\bC$. Suppose first that $N\ge K$. Fix a unit vector $\bh_0$ of the class, reveal it to the estimator, and draw $\bm_0$ uniformly from a ball of radius $R$ whose center has norm $2R$. For large $R$ all these pairs are in the class. As $\norm{\widehat{\bX}-\bh_0\bm_0^T}_F\ge\norm{\widehat{\bX}{}^T\bar\bh_0-\bm_0}$, the estimator does no better than one of $\bm_0$ in a linear regression. Given $\bC$, the posterior of $\bm_0$ tends, as $R\to\infty$, to a Gaussian with covariance $\sigma^2$ times the inverse Gram matrix, which is at least $\frac{\sigma^2}{1+\delta}\bI$ when~\eqref{I1} holds. By Anderson's inequality~\cite{anderson1955}, no estimate has a larger probability of an error below a given level than the posterior mean. If $K>N$, reveal a unit vector $\bm_0$ instead and draw $\bh_0$ from such balls inside the cone $\sqrt L\norm{\bB\bh}_\infty\le\frac2{\sqrt5}\mu\norm\bh$, which contains balls of any radius, arbitrarily far from the origin; \eqref{I3} replaces~\eqref{I1}. In both cases, with $d=\max(K,N)\ge\frac{K+N}2$ and a standard Gaussian vector $\bg\in\F^d$, the error exceeds $0.4\,\sigma\sqrt{K+N}$ with a probability of at least $\Pro(\norm\bg>0.584\sqrt d)\ge0.55$ in the limit, given a $\bC$ with \eqref{I1} and \eqref{I3}. By Lemma~\ref{lem:iso}, such $\bC$ have probability at least $1-\epsilon\ge0.9$, and they are independent of the signals and the noise. The average over the prior, $\bC$ and $\bn$ is thus at least $0.495$, and the maximum over the class is not smaller than the average: for every estimator there is a pair in the class for which the error exceeds $0.4\,\sigma\sqrt{K+N}$ with probability at least $0.49$. Up to a constant and the confidence term in $\sigma_*$, \emph{every} stationary point of~\eqref{eq:P} thus reaches the best possible accuracy. Rates of this order, up to logarithms, are known for estimators computed by convex programming and by gradient descent~\cite{chen2023noisy}; here they hold for the stationary points of an objective, whatever the algorithm that finds them.

\emph{Relation to known guarantees.} The guarantee for gradient descent in~\cite{li2019rapid} also starts from a spectral estimate and holds for a number of samples of a similar order (Table~\ref{tab:cmp}). It requires a start within a relative error of $2/75$ and follows the iterates of a regularized method. Here the anchor only has to satisfy $\tau<\frac12$, i.e., an angle to the true filter below $26.6^\circ$, and the conclusion covers all points of $\Hs$, including those farther from the solution than the anchor. The convex program of~\cite{ahmed2014} needs no initial estimate, but it works with $KN$ unknowns. Problem~\eqref{eq:P} is in this sense between the two: it uses one spectral computation to choose its feasible set, and from there on it can be treated like a convex problem with $K$ unknowns, in that any stationary point is the solution. As in the works of Table~\ref{tab:cmp}, one of the two subspaces is Gaussian and the other is arbitrary up to its coherence.

\section{A Linearly Convergent Algorithm}\label{sec:alg}

By~\eqref{eq:key} the direction to $\hh$ is always a descent direction, with a slope proportional to $\varphi$. For exact data the minimum of $\varphi$ is $0$, so the step length can be set as in Polyak's method~\cite{polyak1969}. Let $\bg(\bh)$ be the gradient $\bB^H(\overline{\bC\bm}\odot\br)$, or its real part for $\F=\R$, projected on $\ba^\perp$, and let $P_\Hs$ be the projection on $\Hs$. From any $\bh_1\in\Hs$ and with a step parameter $\lambda>0$, we iterate, for $k\ge1$,
\begin{equation}
  \bh_{k+1}=P_\Hs\Big(\bh_k-\frac{2\lambda\,\varphi(\bh_k)}{\norm{\bg_k}^2}\,\bg_k\Big),\qquad \bg_k=\bg(\bh_k),
  \label{eq:pgd}
\end{equation}
until $\varphi(\bh_k)=0$. Let $\Gamma=\max\norm{\A(\bd,\bm(\bh))}$ over $\bh\in\Hs$ and unit $\bd\perp\ba$, where $\bm(\bh)$ is the inner minimizer.

\begin{theorem}[Linear convergence]\label{thm:rate}
Under the assumptions of Theorem~\ref{thm:inv} and for $0<\lambda<2\kappa$, the iterates~\eqref{eq:pgd} satisfy, from every starting point in $\Hs$,
\begin{equation}
  \norm{\bh_{k+1}-\hh}^2\le(1-\gamma)\norm{\bh_k-\hh}^2
  \label{eq:rate}
\end{equation}
with $\gamma=\frac{\lambda(2\kappa-\lambda)(1-2\delta)}{1-\delta}\,\norm\hm^2\big/\big(\Gamma^2(1+\sqrt{1+\rho^2})^2\big)$.
\end{theorem}

\begin{IEEEproof}
Since $\hh\in\Hs$ and $P_\Hs$ is non-expansive, \eqref{eq:key} gives
\[
  \norm{\bh_{k+1}-\hh}^2\le\norm{\bh_k-\hh}^2-\lambda(2\kappa-\lambda)\frac{(2\varphi(\bh_k))^2}{\norm{\bg_k}^2} .
\]
Here $2\varphi(\bh_k)=\norm{\br_k}^2$, and $\norm{\bg_k}\le\Gamma\norm{\br_k}$ by \eqref{eq:opt}, so the last term is at least $\lambda(2\kappa-\lambda)\norm{\br_k}^2/\Gamma^2$. Next, $\hh-\bh_k=\bp+(c-1)\bh_k$ is orthogonal to $\ba$, so $c-1=-\ip\ba\bp$ and $\norm{\hh-\bh_k}\le(1+\norm{\bh_k})\norm\bp$ with $\norm{\bh_k}\le\sqrt{1+\rho^2}$. Combine this with \eqref{eq:rlow}.
\end{IEEEproof}

The best rate is at $\lambda=\kappa$. We use $\lambda=\frac12$, i.e., the step $\varphi(\bh_k)/\norm{\bg_k}^2$, which is admissible whenever $\kappa>\frac14$. This holds in the setting of Theorem~\ref{thm:main}, where $\rho=\frac12$ and $\kappa\ge\frac12$. For the larger radius $\rho=1$ it holds if $(1-\theta)(1-\tau)>\frac12$, e.g., for $\delta\le\frac1{16}$ and $\tau\le0.38$; for poorer anchors, convergence with this step is an empirical observation. Appendix~\ref{app:gamma} bounds $\Gamma/\norm\hm$ by a multiple of $1+\delta\mumax\sqrt K$, a worst case that we did not observe. Algorithm~\ref{alg} summarizes the method.

\begin{algorithm}[t]
\caption{Invex blind deconvolution}\label{alg}
\begin{algorithmic}[1]
\Require $\by$, $\bB$, $\bC$, $\rho$, $\mu$, $T$
\State $\ba\gets$ leading left singular vector of $\A^*(\by)$
\State $\bh\gets P_\Hs(\ba)$
\For{$k=1,2,\dots$ until $\norm\br$ is small}
  \State $\bm\gets\arg\min_{\bm}\norm{\A(\bh,\bm)-\by}$;\ \ $\br\gets\A(\bh,\bm)-\by$
  \State $\bg\gets\bB^H(\overline{\bC\bm}\odot\br)$;\ \ $\bg\gets\bg-\ip\ba\bg\,\ba$
  \State $\bh\gets P_\Hs\big(\bh-\tfrac{\norm\br^2}{2\norm\bg^2}\,\bg\big)$ \Comment{Polyak step, $\lambda=\frac12$}
  \State \textbf{if} $T$ divides $k$ \textbf{then} $\bh\gets\ba\gets\bh/\norm\bh$ \Comment{Re-centring}
\EndFor
\State \Return $\bB\bh$, $\bC\bm$
\end{algorithmic}
\end{algorithm}

\emph{Implementation.} The inner problem has condition number at most $(1+\delta)/(1-\delta)$ by \eqref{I1}, so a few conjugate gradient steps with products by $\bB$ and $\bC$ can replace a direct solver. Where the flatness bound is inactive, $P_\Hs$ is a rescaling of $\bh-\ba$; otherwise we use the alternating direction method of multipliers on the splitting $\bw=\bB\bh$, whose steps are explicit because $\bB^H\bB=\bI$. For noisy data the minimum of $\varphi$ is unknown, and the step is chosen by backtracking, with a fixed anchor.

\emph{Re-centring.} A poor anchor can leave $\hh$ outside $\Hs$. For exact data, Algorithm~\ref{alg} thus replaces $\ba$ by $\bh/\norm\bh$ after every $T$ steps, which keeps the value of $\varphi$. If the assumptions of Theorem~\ref{thm:rate} hold in one round, they hold in all later ones. Indeed, \eqref{I1}--\eqref{I3} do not depend on the anchor, and the steps from $\ba$ give $\norm{\bh-\hh}\le\tau$ by~\eqref{eq:rate}. The sine of the angle between $\bh$ and $\hh$ is thus at most $\tau/\norm\hh=\tau/\sqrt{1+\tau^2}$, so its tangent $\tau'$ is at most $\tau$. The new target is a multiple of $\hh$ of norm $\sqrt{1+\tau'^2}\le\norm\hh$ and thus in the new set, $\theta$ in~\eqref{eq:theta} does not increase and $\kappa$ does not decrease. For anchors with $\hh$ outside the first set, the benefit of re-centring is an empirical observation (Section~\ref{sec:cmp}).

\emph{Choice of $\rho$ and $\mu$.} The target is in $\Hs$ if $\rho\ge\tau$ and $\mu\ge\sqrt{1+\rho^2}\,\mu_0$. We suggest $\rho=1$, which covers all anchors within $45^\circ$ of $\bh_0$. The value $\mu=\sqrt{1+\rho^2}\,\mumax\sqrt K$ never excludes $\hh$, and smaller values reduce the sample size in~\eqref{eq:L1}.

\section{Numerical Experiments}\label{sec:exp}

Unless stated otherwise the signals are real, $\bB$ holds the first $K$ columns of the unitary DFT (a filter of length $K$, $\mumax=1$), $\bh_0$ and $\bm_0$ are Gaussian vectors of unit norm, $K=N=20$, $\rho=1$ and $\mu=4$, where $\mu_0\le3.2$. Algorithm~\ref{alg} uses $T=50$ and at most 2000 steps. A trial succeeds when the relative error of $\bh\bm^T$ is below $10^{-5}$. The code is available at \texttt{\url{https://github.com/samuelpinilla/invex-deconvolution}}.

\subsection{Validation of the Theory}

\begin{figure}[ht]
  \centering
  \includegraphics[width=\columnwidth]{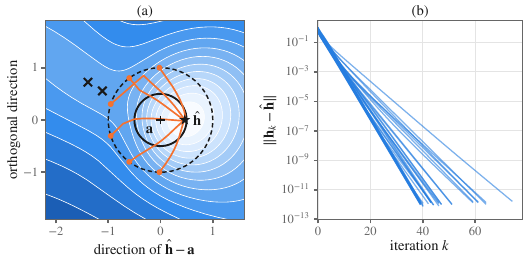}
  \caption{(a) $\varphi$ on the plane $\ip\ba\bh=1$ for $K=N=3$, $L=18$ (darker is larger), with the anchor ($+$), the target ($\star$), the balls $\rho=\frac12$ (solid) and $\rho=1$ (dashed), and descent paths from the boundary (orange). The crosses are a spurious local minimizer and a saddle point outside the balls (instance chosen to show them). (b) Error of~\eqref{eq:pgd} for $L=4(K+N)$, $\rho=\frac12$, on 31 problems started on the boundary of the ball.}
  \label{fig:land}
\end{figure}

\emph{Landscape.} Fig.~\ref{fig:land}(a) shows $\varphi$ on the whole plane $\ip\ba\bh=1$ for a small problem. The function is not convex, and a spurious local minimizer exists at distance $1.57$ from the anchor, so for this instance no result on the whole plane is possible and a restriction such as $\Hs$ is necessary. Inside the balls we found no stationary point other than the target, and all paths from the boundary reach it.

\begin{table}[t]
\centering
\caption{Validation of Theorem~\ref{thm:inv} for $\rho=\frac12$: quality of the anchor, measured $\delta$ and $\kappa$, and recovery from 10 starts in $\Hs$ per problem}
\label{tab:val}
\setlength{\tabcolsep}{4.5pt}
\begin{tabular}{@{}rccccc@{}}
\toprule
$\frac L{K+N}$ & \shortstack{$\tau$\\median (max)} & \shortstack{Problems\\with $\tau<\frac12$} & \shortstack{$\delta$\\median} & \shortstack{$\kappa$\\minimum} & \shortstack{Starts\\recovered} \\
\midrule
3 & 0.48 (0.86) & 16/30 & 2.29 & 0.37 & 160/160 \\
4 & 0.42 (0.61) & 24/30 & 2.04 & 0.45 & 240/240 \\
6 & 0.33 (0.44) & 30/30 & 1.35 & 0.53 & 300/300 \\
10 & 0.22 (0.39) & 30/30 & 0.98 & 0.61 & 300/300 \\
20 & 0.15 (0.19) & 30/30 & 0.64 & 0.67 & 300/300 \\
40 & 0.11 (0.13) & 30/30 & 0.42 & 0.71 & 300/300 \\
\bottomrule
\end{tabular}
\end{table}

\emph{Invexity.} For 30 problems per value of $L$, Table~\ref{tab:val} reports, for those with $\hh$ in the ball, the largest $\delta$ in \eqref{I1}, \eqref{I2} and the lower bound of \eqref{I3}, which are all that Theorem~\ref{thm:inv} uses, and the smallest ratio $-D\varphi(\bh)[\hh-\bh]/(2\varphi(\bh))$, the best $\kappa$ in~\eqref{eq:key}, over 1000 points of $\Hs$ per problem, a quarter of them drawn around the direction opposite to the target. These are sampled values and not certificates. The ratio was positive at every point, and every start in $\Hs$ led to the target, also for small $L$, where $\delta>\frac12$ and Theorem~\ref{thm:inv} does not apply. The condition on $\delta$ is therefore sufficient but not necessary. In the same way, the explicit constants in Lemma~\ref{lem:iso} are conservative: for $K=N=20$, $\mu=2$ and $\epsilon=0.01$, Theorem~\ref{thm:main} asks for $L\approx10^8$, whereas $L=160$ was enough here. The informative part of the lemma is the scaling with $K$, $N$ and the coherences.

\begin{figure*}[t]
  \centering
  \includegraphics[width=\textwidth]{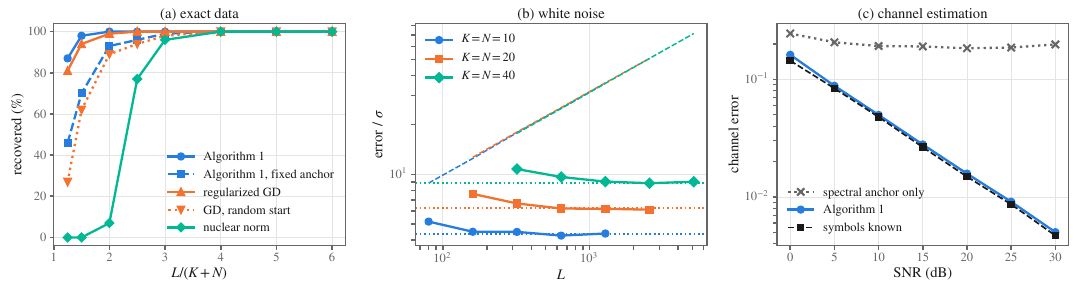}
  \caption{(a) Exact data: recovery rate over 100 trials against the number of samples; the dashed blue curve is Algorithm~\ref{alg} without re-centring. (b) White noise of level $\sigma=0.01$: median of $\norm{\bh\bm^T-\bh_0\bm_0^T}_F/\sigma$ over 50 trials (markers), the value $\sqrt{K+N-1}$ (dotted), and $\norm\bn/\sigma$ (dashed). (c) Channel estimation: median error of the channel over 50 trials against the SNR.}
  \label{fig:res}
\end{figure*}

\emph{Convergence.} Fig.~\ref{fig:land}(b) shows the linear rate of Theorem~\ref{thm:rate} from starts on the boundary of the ball, about half of them at the point farthest from the target. The error decreased monotonically in all runs and reached $10^{-12}$ in 40 to 75 iterations. For $K=N=50$, $100$, $200$ and $400$ with $L=4(K+N)$ and a fixed anchor, three problems each, all pairs were recovered in 44 to 83 iterations, so the count hardly depends on the dimension.

\emph{Noise.} Fig.~\ref{fig:res}(b) tests part~3 of Theorem~\ref{thm:main} with $\rho=1$, $\mu=6$, $K=N\in\{10,20,40\}$ and $L$ from $4(K+N)$ to $64(K+N)$. From $L=8(K+N)$ on, the median error is between $0.97$ and $1.09$ times $\sigma\sqrt{K+N-1}$, the value suggested by the number of degrees of freedom, and it does not grow with $L$, while $\norm\bn$ does. Over all 750 problems the error was at most $1.38\norm{\A^*(\bn)}$, against the factor $7$ in~\eqref{eq:seven}. The order of the bound is thus sharp in practice.

\emph{All stationary points.} Theorem~\ref{thm:noise} bounds the error of every stationary point, and not only of the one reached from the anchor. We test this for $L=8(K+N)$, $\rho=1$ and $\mu=6$, with 20 starts on the boundary of the ball for each of 500 problems. The error is either white noise or adversarial, namely the data of another random pair, which has the same structure as the signal. For white noise at 0 to 40~dB, and for the wrong pair at 10 to 40~dB, all 20 starts led to the same point, up to a relative difference of $10^{-6}$. The largest ratio of the error to $\norm{\A^*(\bn)}$ was $1.22$ for white noise and $0.74$ for the wrong pair (Fig.~\ref{fig:checks}(d)), against the factor $7$ of Theorem~\ref{thm:main}. At 0~dB the wrong pair is as strong as the true one, and neither the anchor nor any method can tell them apart. In 26 of these 50 problems the solution was outside the ball, and in 5 the starts led to different points. This is consistent with the assumption in Theorem~\ref{thm:main} that $\norm{\A^*(\bn)}$ is small compared with the signal.

\subsection{Comparison and Parameters}\label{sec:cmp}

\emph{Recovery.} Fig.~\ref{fig:res}(a) compares Algorithm~\ref{alg} with nuclear norm minimization~\cite{ahmed2014}, the regularized gradient descent (GD) of~\cite{li2019rapid} from its spectral start, and GD from a random start~\cite{dong2019}. Algorithm~\ref{alg} recovered all pairs for $L\ge2(K+N)$, and 87 and 98 of 100 for $L=1.25(K+N)$ and $1.5(K+N)$, against 81 and 94 for regularized GD. The nuclear norm needed $L\ge4(K+N)$ to recover all. With a fixed anchor, the outcome of the method was explained by the quality of the anchor: over all 800 trials, it succeeded exactly when $\tau<\rho$ for $\rho=\frac12$, and with a single exception for $\rho=1$. Its failures thus come from a set that misses the solution, and not from spurious stationary points. Re-centring removes most of them: it solved 81 of the 95 problems with $\tau\ge1$, in a median of 5 rounds.

\begin{figure*}[t]
  \centering
  \includegraphics[width=\textwidth]{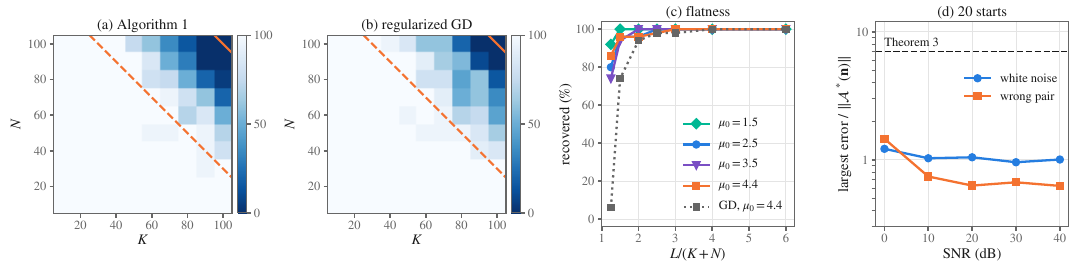}
  \caption{(a), (b) Recovery rate in \% over 20 trials for $L=200$ samples against the dimensions; the solid line is $K+N=L$ and the dashed one $K+N=0.65L$. (c) Recovery rate of Algorithm~\ref{alg} over 50 trials for filters of flatness $\mu_0$, and of regularized GD for the least flat ones (dotted). (d) Noisy data: largest ratio of the error to $\norm{\A^*(\bn)}$ over 50 problems and 20 starts each, and the factor of Theorem~\ref{thm:main} (dashed).}
  \label{fig:checks}
\end{figure*}

\begin{table}[t]
\centering
\caption{White noise: median relative error of $\bh\bm^T$ over 100 trials}
\label{tab:snr}
\setlength{\tabcolsep}{5pt}
\begin{tabular}{@{}clccccc@{}}
\toprule
 & & \multicolumn{5}{c}{SNR (dB)} \\
$\frac L{K+N}$ & Method & 0 & 10 & 20 & 30 & 40 \\
\midrule
$4$ & Spectral anchor & .94 & .71 & .70 & .71 & .66 \\
 & Algorithm~\ref{alg} & .67 & .18 & .058 & .018 & .0055 \\
 & Regularized GD & .67 & .18 & .058 & .018 & .0055 \\
 & $\bm_0$ known & .38 & .12 & .036 & .011 & .0036 \\
\midrule
$8$ & Spectral anchor & .59 & .47 & .45 & .44 & .44 \\
 & Algorithm~\ref{alg} & .38 & .12 & .037 & .012 & .0038 \\
 & Regularized GD & .38 & .12 & .037 & .012 & .0038 \\
 & $\bm_0$ known & .25 & .079 & .024 & .0081 & .0026 \\
\bottomrule
\end{tabular}
\end{table}

\emph{Noisy data.} Table~\ref{tab:snr} gives the relative error of $\bh\bm^T$ against the SNR, defined as $20\log_{10}(\norm{\by_0}/\norm\bn)$, with $\mu=6$. From 10~dB on, the error of Algorithm~\ref{alg} is proportional to the noise. As a reference, we estimate $\bh$ by least squares with the true $\bm_0$. The price of not knowing $\bm_0$ is a factor between $1.46$ and $1.62$ from 10~dB on, somewhat above the value $\sqrt{(K+N-1)/K}\approx1.40$ suggested by the numbers of unknowns. Regularized GD has the same median errors.

\emph{Dimensions.} Fig.~\ref{fig:checks}(a) and~(b) show the recovery rate for $L=200$ samples and all $K,N\in\{10,20,\dots,100\}$, with $\mu=6$. The transition follows lines of constant $K+N$, as predicted by Lemma~\ref{lem:iso}, where $K$ and $N$ enter through their sum up to a logarithm. For $K+N\le\frac12L$ both methods recovered all 900 pairs, and for $K+N\le0.65L$ Algorithm~\ref{alg} recovered more than $99\%$. Over all 2000 problems it recovered 1733 and regularized GD 1749. The two differ mainly close to the limit $K+N=L$, where GD is ahead ($53\%$ against $26\%$ for $K+N=0.85L$): with so few samples the anchor is poor, and GD is not confined to a set around it. The invex formulation thus adds its guarantee without a loss of performance over most of the range.

\emph{Flatness.} The sample size in Lemma~\ref{lem:iso} grows with $\mu^2$. To see the effect of flatness we generate filters with $\mu_0=1.5$, $2.5$, $3.5$ and $4.4$, by moving a random filter toward an impulse, whose spectrum is flat, or toward a constant filter, which attains the largest possible value $\sqrt K\approx4.47$, and set $\mu=\sqrt2\,\mu_0$. Fig.~\ref{fig:checks}(c) shows that Algorithm~\ref{alg} depends little on $\mu_0$: it recovered at least $94\%$ of the pairs from $L=1.5(K+N)$ on, and all from $L=3(K+N)$ on. Regularized GD, with up to $10^4$ steps, behaved in the same way for $\mu_0\le3.5$, but for $\mu_0=4.4$ it recovered only $6\%$ and $74\%$ at $L=1.25(K+N)$ and $1.5(K+N)$, against $86\%$ and $96\%$ for Algorithm~\ref{alg}. The dependence on $\mu$ in the theory may thus be a feature of the proof, which needs \eqref{I1} and \eqref{I2} for all flat filters at once.

\emph{Parameters.} For $L=3(K+N)$ and $\mu=4$, Algorithm~\ref{alg} recovered all 50 problems for each of the radii $\rho=\frac14,\frac12,1,2,4$. With $\rho=1$ it recovered all for $\mu=3$, $\mu=4$ and without the flatness bound, and 39 for $\mu=2$, which often excludes the solution. The method is thus insensitive to both parameters as long as $\mu$ is not too small.

\emph{Other subspaces.} We replaced the Gaussian matrix $\bG$ by random signs and by columns of a cosine basis with random signs in time, for real and complex signals. The theory does not cover these matrices, but the behavior was the same: all 50 problems were recovered in every case for each $L$ from $2(K+N)$ to $8(K+N)$.

\subsection{Channel Estimation}

A block of $N=96$ QPSK symbols is spread by a random code of length $L=1024$ and sent over an unknown channel with $K=24$ complex taps of exponentially decaying power. The receiver knows the code but no training sequence; one pilot symbol resolves the phase. Here $\bC$ is the DFT of a matrix with entries in $\{\pm1,\pm i\}$ and not Gaussian, so the example also tests the method outside the setting of the theory. We set $\mu=6$. White noise is added at SNRs from 0 to 30~dB. The error of an estimate $\bh$ is the sine of its angle with $\bh_0$. As a reference, we estimate the channel by least squares with all symbols known.

Fig.~\ref{fig:res}(c) shows the median error. From 5~dB on, Algorithm~\ref{alg} is within $7\%$ of the reference, and within $13\%$ at 0~dB, so little is lost by not knowing the symbols. All symbols were detected in all trials from 5~dB on, and $98\%$ of them at 0~dB. Regularized GD reached the same errors: for these data both methods arrive at the same solution. The spectral anchor alone is not sufficient: its error stays near $0.19$ at high SNR, and the optimization reduces it by a factor of about 40 at 30~dB.

\section{Conclusion}

This paper showed that blind deconvolution under a subspace model can be posed as an invex problem, without lifting. Eliminating one signal by least squares and restricting the other to a convex set around a spectral anchor leaves an objective whose only stationary point is the solution, once the number of samples is proportional to the number of unknowns, up to a logarithm and coherence factors. With white noise that is small compared with the signal, every stationary point attains the best possible order of accuracy, and for exact data a projected gradient method with a fixed step rule converges linearly from any point of the set if the anchor is good enough. The experiments show the same behavior with far fewer samples than the proofs ask for. Together, these results indicate that a bilinear inverse problem can offer the reliability usually associated with convex programs while keeping the size of the original signals. The construction, which consists of a normalization, an elimination and an explicit kernel, does not seem specific to convolutions, and it may be of use in related bilinear problems such as self-calibration.

\appendices

\section{Proof of Lemma~\ref{lem:iso}}\label{app:iso}
Let $\norm{\bh_0}=\norm{\bm_0}=1$ and
\[
t_0=\frac{\delta^2L}{200\mu^2},\ \varepsilon=\frac\delta{24\mumax\sqrt K}\le1,\ M_1=\Big(\frac{72\mumax\sqrt K}\delta\Big)^{2K}\!\!.
\]
By \eqref{eq:L1}, $t_0\ge2K\log\frac{360\mumax\sqrt K}\delta+5N+\log\frac{12}\epsilon$. In particular $N\le t_0/5$ and $t_0\le L/200$. For $\bw\in\C^K$ we use
$\norm{\bB\bw}_\infty\le\max_\ell\norm{\bb_\ell}\norm\bw=\mumax\sqrt{K/L}\,\norm\bw$.

\emph{Nets.} Let $\mathcal N$ be a maximal $\varepsilon$-separated subset of $S_\mu$. It is an $\varepsilon$-net of $S_\mu$ contained in $S_\mu$, and $|\mathcal N|\le(1+2/\varepsilon)^{2K}\le M_1$. Let $\mathcal P$ be a $\frac12$-net of the unit sphere of $\F^K$ with $|\mathcal P|\le5^{2K}$, and $\mathcal V$ a $\frac14$-net of the unit sphere of $\F^N$ with $|\mathcal V|\le9^{2N}$.

\emph{Event 1: $\norm\bG\le3\sqrt L$.} In the real case $\norm\bG\le\sqrt L+\sqrt N+s$ with probability at least $1-e^{-s^2/2}$. In the complex case apply this to the real and imaginary parts: $\norm\bG\le\sqrt2(\sqrt L+\sqrt N+s)$ with probability at least $1-2e^{-s^2/2}$. Take $s=\sqrt L$ and use $N\le L/1000$. The failure probability is at most $2e^{-L/2}\le\epsilon/6$.

\emph{Event 2: $\norm{\bS-\bI}\le\delta/2$, which gives \eqref{I3}.} Here $\bS=\sum_\ell\xi_\ell\bb_\ell\bb_\ell^H$ with $\xi_\ell=|(\bC\bm_0)_\ell|^2$, so that $\norm{\A(\bp,\bm_0)}^2=\bp^H\bS\bp$.

The vector $\bC\bm_0$ is $\bU$ times a standard Gaussian vector. In the complex case the $\xi_\ell$ are independent exponential variables of mean $1$. In the real case $\xi_{-\ell}=\xi_\ell$ (indices modulo $L$); otherwise they are independent, exponential of mean $1$ if $\ell\ne-\ell$ and $\chi^2_1$ if $\ell=-\ell$. Group equal variables: $\bS-\bI=\sum_j(\xi_j-1)\bP_j$ with independent $\xi_j$, $\bP_j\succeq0$, $\sum_j\bP_j=\bI$ and $\norm{\bP_j}\le\beta:=2\mumax^2K/L$.

\emph{Moments.} For all $k\ge2$, $|\E(\xi_j-1)^k|\le\frac{k!}2\,2^k$. For the exponential, $\E e^{s(\xi-1)}=e^{-s}/(1-s)$ has the coefficients $a_k=\sum_{i\le k}(-1)^i/i!\in[0,\frac12]$ for $k\ge2$. For $\chi_1^2$, $\E e^{s(\xi-1)}=\exp(\frac12\sum_{n\ge2}(2s)^n/n)$ has non-negative coefficients of size at most $2^ka_k$.

\emph{Bernstein inequality.} Let $\bY_j=\pm(\xi_j-1)\bP_j$. As $\bP_j^k\preceq\beta^{k-1}\bP_j$, $\E\bY_j^k\preceq\frac{k!}2(2\beta)^{k-2}\,4\beta\bP_j$ for $k\ge2$. This is the hypothesis of the matrix Bernstein inequality for subexponential summands~\cite[Theorem~6.2]{tropp2012} with $R=2\beta$ and $\sigma^2=\norm{\sum_j4\beta\bP_j}=4\beta$. Hence, by \eqref{eq:L2},
\[
\begin{aligned}
\Pro\big(\norm{\bS-\bI}\ge\tfrac\delta2\big)&\le2K\exp\Big(-\frac{\delta^2/8}{4\beta+\beta\delta}\Big)\\
&\le2K\exp\Big(-\frac{\delta^2L}{96\mumax^2K}\Big)\le\frac\epsilon2 .
\end{aligned}
\]

\emph{Event 3, which gives \eqref{I1}.} Fix $\bh\in\mathcal N$ and $\bu\in\mathcal V$. Then $\bG\bu$ is standard Gaussian and $\norm{\A(\bh,\bu)}^2=(\bG\bu)^H\bQ\,\bG\bu$ with $\bQ=\bU^H\diag(|\bB\bh|^2)\bU\succeq0$,
\[
\tr\bQ=\norm{\bB\bh}^2=1,\ \ \norm\bQ\le\tfrac{\mu^2}L,\ \  \norm\bQ_F^2\le\norm\bQ\tr\bQ\le\tfrac{\mu^2}L .
\]
(In the real case replace $\bQ$ by its real part; the trace is the same and the norms do not increase.) By the bound of Laurent and Massart for weighted $\chi^2$ sums~\cite[Lemma~1]{laurent2000}, with probability at least $1-2e^{-t_0}$,
\[
\begin{aligned}
\big|\norm{\A(\bh,\bu)}^2-1\big|&\le2\norm\bQ_F\sqrt{t_0}+2\norm\bQ t_0\\
&\le\tfrac{2\delta}{\sqrt{200}}+\tfrac{2\delta^2}{200}\le0.15\,\delta .
\end{aligned}
\]
For a Hermitian matrix the norm is at most twice the maximum of its quadratic form over a $\frac14$-net. So, outside an event of probability $2M_19^{2N}e^{-t_0}$, $|\norm{\A(\bh,\bu)}^2-1|\le0.3\,\delta\le\delta/2$ for all $\bh\in\mathcal N$ and all unit $\bu$. For $\bh\in S_\mu$ choose $\bh'\in\mathcal N$ with $\norm{\bh-\bh'}\le\varepsilon$. On Event~1
\[
\begin{aligned}
\big|\norm{\A(\bh,\bu)}-\norm{\A(\bh',\bu)}\big|&\le\norm{\bB(\bh-\bh')}_\infty\norm\bG\\
&\le\varepsilon\,\mumax\sqrt{K/L}\;3\sqrt L=\delta/8 .
\end{aligned}
\]
Since $\sqrt{1+\delta}-\sqrt{1+\delta/2}\ge\delta/5$ and $\sqrt{1-\delta/2}-\sqrt{1-\delta}\ge\delta/4$ for $\delta\le\frac12$, \eqref{I1} follows.

\emph{Event 4, which gives \eqref{I2}.} Let $\norm\bu=\norm\bp=1$, $\bp\perp\bh$, and $\bu=\alpha\bm_0+\bu_\perp$ with $\bu_\perp\perp\bm_0$. First, as $\bh^H\bp=0$,
\[
|\ip{\A(\bh,\bm_0)}{\A(\bp,\bm_0)}|=|\bh^H\bS\bp|=|\bh^H(\bS-\bI)\bp|\le\delta/2 .
\]
Second, let the columns of $\bW$ be an orthonormal basis of $\bm_0^\perp$. Then $\ip{\A(\bh,\bu_\perp)}{\A(\bp,\bm_0)}=\ip{\bG\bu_\perp}{\bv_{\bh,\bp}}$ with
\[
\bv_{\bh,\bp}=\bU^H\big(\overline{\bB\bh}\odot\bB\bp\odot\bU\bG\bm_0\big),
\]
so its modulus is at most $\norm{\bu_\perp}\norm{(\bG\bW)^H\bv_{\bh,\bp}}$. The matrix $\bG\bW$ is standard Gaussian and independent of $\bG\bm_0$, hence of $\bv_{\bh,\bp}$ and of Event~2. (In the real case $\bv_{\bh,\bp}$ is real, being a product of real circulant matrices applied to $\bG\bm_0$.) On Event~2, for any $\bh,\bp$, not necessarily orthogonal,
\begin{equation}\label{eq:v}
\norm{\bv_{\bh,\bp}}\le\norm{\bB\bh}_\infty\,(\bp^H\bS\bp)^{1/2}\le1.12\,\norm{\bB\bh}_\infty\norm\bp .
\end{equation}
Fix $\bh\in\mathcal N$ and $\bp\in\mathcal P$. Conditionally on $\bG\bm_0$, Gaussian concentration gives, with probability at least $1-e^{-t_0}$,
\[
\begin{aligned}
\norm{(\bG\bW)^H\bv_{\bh,\bp}}&\le\frac{1.12\mu}{\sqrt L}\big(\sqrt N+\sqrt{2t_0}\big)\\
&\le\frac{1.12\mu}{\sqrt L}\,1.87\sqrt{t_0}\le0.15\,\delta .
\end{aligned}
\]
Since $\bv_{\bh,\bp}$ is linear in $\bp$, the supremum over all unit $\bp$ is at most twice the maximum over $\mathcal P$, so at most $0.3\,\delta$, for all $\bh\in\mathcal N$, outside an event of probability $M_15^{2K}e^{-t_0}$. Passing to $\bh\in S_\mu$ costs at most $\norm\bG\cdot1.12\,\varepsilon\mumax\sqrt{K/L}\le0.14\,\delta$, by \eqref{eq:v} and Event~1. The sum is below $\delta/2$. Altogether
\[
|\ip{\A(\bh,\bu)}{\A(\bp,\bm_0)}|\le\tfrac\delta2\big(|\alpha|+\norm{\bu_\perp}\big)\le\tfrac\delta{\sqrt2}\le\delta .
\]

\emph{Event 5, which gives \eqref{I4}.} For unit $\bp\in\F^K$ and $\bu=\alpha\bm_0+\bu_\perp\in\F^N$,
\[
\begin{aligned}
&\bp^H\big(\A^*(\by_0)-\bh_0\bm_0^T\big)\bar\bu\\
&\ =\ip{\A(\bp,\bu)}{\A(\bh_0,\bm_0)}-\ip\bp{\bh_0}\ip\bu{\bm_0}\\
&\ =\bar\alpha\,\bp^H(\bS-\bI)\bh_0+\ip{\bG\bu_\perp}{\bv_{\bp,\bh_0}} .
\end{aligned}
\]
The first term is at most $|\alpha|\delta/2$. In the second, $\norm{\bv_{\bp,\bh_0}}\le\norm{\bB\bh_0}_\infty(\bp^H\bS\bp)^{1/2}\le1.12\mu/\sqrt L$, since the moduli of $\bB\bp$ and $\bB\bh_0$ enter symmetrically and $\mu\ge\mu_0$. The argument of Event~4 with the single vector $\bh_0$ and the net $\mathcal P$ for $\bp$ bounds it by $0.3\,\delta\norm{\bu_\perp}$ outside an event of probability $5^{2K}e^{-t_0}$. The sum is at most $\delta/\sqrt2$. (In the real case the matrix is real, so real $\bp,\bu$ suffice.)

\emph{Total failure probability.} Let $Q=360\mumax\sqrt K/\delta$. The bound on $t_0$ reads
\[
  e^{-t_0}\le Q^{-2K}\,e^{-5N}\,\frac\epsilon{12} .
\]
As $72\cdot5=360$, $M_1\,5^{2K}=Q^{2K}$. Moreover $M_1\le Q^{2K}$, $5^{2K}\le Q^{2K}$ and $9^{2N}=e^{2N\log9}\le e^{5N}$. The failure probabilities are thus at most
\[
  2M_1\,9^{2N}e^{-t_0}\le\tfrac{2\epsilon}{12},\quad
  M_1\,5^{2K}e^{-t_0}\le\tfrac\epsilon{12},\quad
  5^{2K}e^{-t_0}\le\tfrac\epsilon{12}
\]
for Events~3, 4 and~5. Their sum is $\frac\epsilon3$. Adding $\frac\epsilon6$ (Event~1) and $\frac\epsilon2$ (Event~2) gives $\epsilon$. \hfill\IEEEQED

\section{Two Remarks on Constants}
\subsection{Bound on $\Gamma$ in Theorem~\ref{thm:rate}}\label{app:gamma}
On the events of Appendix~\ref{app:iso}, with $\bm=c\,\hm+\be$ as in the proof of Theorem~\ref{thm:inv}, $|c|\norm\bh\le\norm\hh$, $\norm\bp\le\norm\hh$ and $\norm\bh\ge1$, for unit $\bd$,
\begin{multline*}
\norm{\A(\bd,\bm)}\le|c|\norm{\A(\bd,\hm)}+\norm{\bB\bd}_\infty\norm{\bC\be}\\
\le\norm\hh\norm\hm\Big(\sqrt{1+\tfrac\delta2}+\tfrac{3\,\delta\,\mumax\sqrt K}{1-\delta}\Big).
\end{multline*}
So $\Gamma\le C(1+\delta\mumax\sqrt K)\norm\hm$ for $\tau\le1$ and $\delta<\frac12$.

\subsection{Near-Isometry Over Matrices of Rank Two}\label{app:rank2}
Model M2 of~\cite{charisopoulos2021} has a deterministic and a Gaussian factor, both real. We read it by analogy with the complex rows $\sqrt L\,\bb_\ell^H$ as the deterministic factor. Proposition~4.9 there gives a near-isometry in the $\ell_1$ norm over all matrices of rank at most two, with a failure probability of at most
\[
4\exp\!\Big(c_1(K+N+1)\log\!\Big(c_2\Big(1+\frac{\sigma_{1,\max}}{\sigma_{1,\min}}\Big)\Big)-\frac{c_3\,\sigma_{1,\min}^2}L\Big),
\]
where $\sigma_{1,\min}$ and $\sigma_{1,\max}$ are the minimum and the maximum of $\sum_\ell\sqrt L|\bb_\ell^H\bq|$ over $\norm\bq=1$. For the first $K$ columns of the unitary DFT and $\bq=K^{-1/2}(1,\dots,1)^T$, $\sqrt L|\bb_\ell^H\bq|\le\min\{\sqrt K,\frac L{2\sqrt K|\ell|}\}$, so that $\sigma_{1,\min}\le CL\log(eK)/\sqrt K$, whereas $\bq=(1,0,\dots,0)^T$ gives $\sigma_{1,\max}\ge L$. The logarithm in the bound is thus at least of the order of $\log(eK)$, and the bound is informative only if $L\ge cK(K+N)/\log(eK)$. This is a statement on that analysis, not a lower bound for its algorithms. Conditions \eqref{I1}--\eqref{I3} avoid it, because one factor is flat and the other term has a fixed second factor.

\bibliographystyle{IEEEtran}
\bibliography{refs}

\end{document}